\documentclass[11pt,a4paper]{article}

\usepackage[utf8]{inputenc}
\usepackage[T1]{fontenc}
\usepackage{lmodern}
\usepackage[margin=2.5cm]{geometry}
\usepackage{microtype}

\usepackage{amsmath,amssymb,amsthm}
\usepackage{mathrsfs}
\usepackage{mathtools}
\usepackage{bm}

\usepackage{graphicx}
\usepackage{xcolor}
\usepackage{caption}
\usepackage{subcaption}   % if your sections use \subfloat, replace by \usepackage{subfig}
\usepackage{booktabs}
\usepackage{multirow}
\usepackage{array}
\usepackage{float}
\usepackage{algorithm}
\usepackage{algpseudocode}
\usepackage{enumitem}

\usepackage{url}
\usepackage[colorlinks=true,linkcolor=blue,citecolor=blue,urlcolor=blue]{hyperref}

\theoremstyle{definition}

\newtheorem{example}{Example}
\theoremstyle{remark}

\hypersetup{
  pdftitle={Computation of Stabilization Parameters in the SUPG Method by Gradient Boosting on Anisotropic Meshes},
  pdfauthor={Petr Knobloch, Manoj Prakash},
  pdfkeywords={convection-diffusion problems; SUPG method; stabilization parameters; machine learning; anisotropic meshes}
}

\title{Computation of Stabilization Parameters in the SUPG Method
by Gradient Boosting on Anisotropic Meshes}

\author{Petr Knobloch \and
Manoj Prakash\thanks{Corresponding author:
\href{mailto:manoj@karlin.mff.cuni.cz}{\texttt{manoj@karlin.mff.cuni.cz}}}}

\date{Charles University, Prague}

\begin{document}

\maketitle

\begin{abstract}
Stabilized finite element methods for convection-dominated problems
require stabilization parameters whose optimal values are not known.
Extending earlier work in which these parameters were computed by
neural networks, we predict them by gradient boosted regression trees,
using a logarithmic learning target and an enlarged set of local
features. On anisotropically adapted meshes the resulting SUPG
solutions exhibit substantially smaller unphysical values than those
obtained previously, while approximating interior layers at least as
sharply.
\end{abstract}



\section{Introduction}\label{s:intro}

Many physical processes are influenced by convective and diffusive
effects, and the convective transport often dominates the diffusion by
several orders of magnitude. The solutions of the corresponding
equations then typically contain layers, i.e.\ narrow regions in which
the solution changes abruptly, and standard discretizations lead to
spurious oscillations polluting the whole computational domain. In the
context of the finite element method this is addressed by stabilized
methods, which modify the Galerkin discretization by additional terms,
see, e.g., the monographs \cite{RST08,
BJK25}. One of the first and still most widely
used of them is the streamline upwind/Petrov--Galerkin (SUPG) method of
\cite{HB79, BH82}, which is stable and accurate
away from layers, but whose solutions retain unphysical values in the
layer regions.

The SUPG method contains stabilization parameters which determine the
amount of artificial diffusion added along the streamlines, and which
considerably influence the quality of the discrete solution. An optimal
choice of these parameters is not known. A~posteriori parameter
optimization \cite{JKS11, JKW23}
yields solutions of remarkable quality \cite{JK13,
KLS19} but is computationally expensive and depends on
the difficult construction of a suitable target functional. It was
therefore proposed in \cite{KP26} to compute the
stabilization parameters by machine learning: the expensive optimization
is performed once, during training, and a model then predicts the
parameter on a new problem from cheaply computable local quantities.

The use of machine learning for the SUPG parameter has been approached
from several directions in recent years. A line of work initiated by
\cite{MR4678304} treats the parameter as the output of a network
trained on the residual of the partial differential equation itself,
without pre-computed optimized parameters; this was extended to a
convolutional architecture in \cite{yadav2024convstabnet}, to a quantum
neural network in \cite{yadav2023qpde}, and the choice of architecture and
training hyperparameters within this paradigm was studied in
\cite{joshi2021choice}. A separate line replaces the discretization itself
rather than augmenting it, for instance through physics-informed neural
networks \cite{anandh2025improving, hasan2025mesh} or specialized deep learning
schemes \cite{beguinet2023deep}; these approaches are complementary to the
one followed here. We refer to \cite{KP26,KP26-1} for a review of
further related publications.

The present paper is concerned with meshes obtained by anisotropic mesh
adaptation. Such meshes contain cells strongly stretched along the
layers and allow the layers to be resolved with far fewer degrees of
freedom than isotropic refinement requires; they are, at the same time,
the situation in which the approach of \cite{KP26-1} performs
least well, the cell aspect ratios varying over several orders of
magnitude across a single mesh. We propose a different realization of
the same idea, on the same class of meshes and for the same benchmark
problems. The parameter is learned on a logarithmic scale rather
than as a correction factor to a reference value, the set of local
quantities is enlarged and includes quantities evaluated on the
upstream neighbour of each cell, and the regression is carried out by
gradient boosted regression trees instead of a neural network. On the
benchmark problems considered below this reduces the unphysical values
in the discrete solution by up to an order of magnitude while at the
same time sharpening the approximation of the interior layers.

The paper is organized as follows. The remainder of this section
formulates the SUPG method and the quantities associated with it
(Section~\ref{ss:supg}) and summarizes the approach of
\cite{KP26} together with its extension to
anisotropic meshes in \cite{KP26-1}, on which the present
work builds
(Section~\ref{ss:ml}). Section~\ref{s:gb} describes the proposed
model. In Section~\ref{s:compare} it is compared with the neural
network approach on two benchmark problems, and Section~\ref{s:further}
presents further numerical examples. Section~\ref{s:disc} discusses the
scope and the limitations of the approach and Section~\ref{s:concl}
summarizes the conclusions.

% ---------------------------------------------------------------------
\subsection{The SUPG method}\label{ss:supg}

As a model situation we consider the convection--diffusion problem
\begin{equation}\label{eq:cd}
  -\varepsilon\,\Delta u + \bm b\cdot\nabla u = f \ \text{ in } \Omega,
  \qquad u = u_b \ \text{ on } \Gamma^D,
  \qquad \varepsilon\,\frac{\partial u}{\partial\bm n} = g
  \ \text{ on } \Gamma^N,
\end{equation}
where $\Omega\subset\mathbb{R}^2$ is a bounded domain with a polygonal
Lipschitz continuous boundary $\partial\Omega$ decomposed into a
Dirichlet part $\Gamma^D$ of positive one-dimensional measure and a
Neumann part $\Gamma^N$, and $\bm n$ denotes the outward-pointing unit
normal vector to $\partial\Omega$. The diffusivity $\varepsilon>0$ is
assumed to be constant, the convection field
$\bm b\in W^{1,\infty}(\Omega)^2$ divergence free,
$f\in L^2(\Omega)$, $u_b\in H^{1/2}(\Gamma^D)$ and
$g\in H^{-1/2}(\Gamma^N)$. We further assume that the inflow boundary
is a part of the Dirichlet boundary, i.e.\
$\{\mathbf{x}\in\partial\Omega ;\ (\bm b\cdot\bm n)(\mathbf{x})<0\}
\subset\overline{\Gamma^D}$. Under these assumptions \eqref{eq:cd} has
a unique weak solution $u\in H^1(\Omega)$, see, e.g.,
\cite{GT01}. In the applications we have in mind the
convection dominates the diffusion, so that the solution of
\eqref{eq:cd} contains layers.

Let $\mathscr{T}_h$ be a triangulation of $\overline\Omega$ consisting
of triangles and possessing the usual compatibility properties, and let
\[
  W_h = \{v_h\in C(\overline\Omega) ;\
         v_h|_K\in P_1(K)\ \forall\, K\in\mathscr{T}_h\},
  \qquad
  V_h = \{v_h\in W_h ;\ v_h = 0 \ \text{on}\ \Gamma^D\} ,
\]
where $P_1(K)$ is the space of linear functions on $K$. Let
$u_{bh}\in W_h$ be such that its trace on $\Gamma^D$ approximates
$u_b$. The SUPG discretization of \eqref{eq:cd} reads: find
$u_h\in W_h$ with $u_h = u_{bh}$ on $\Gamma^D$ such that
{\small
\begin{equation}
\varepsilon(\nabla u_h,\nabla v_h)+(\mathbf b\cdot\nabla u_h,v_h)
+\sum_{K\in\mathscr T_h}\delta_K
\bigl(-\varepsilon\Delta u_h+\mathbf b\cdot\nabla u_h-f,
\mathbf b\cdot\nabla v_h\bigr)_K
=(f,v_h)+\langle g,v_h\rangle_{\Gamma^N}.
\label{eq:supg}
\end{equation}
}
where $\delta_K\ge 0$ is a stabilization parameter, constant on each
mesh cell, $(\cdot,\cdot)$ and $(\cdot,\cdot)_K$ denote the inner
products in $L^2(\Omega)$ or $L^2(\Omega)^2$ and in $L^2(K)$, and
$\langle\cdot,\cdot\rangle_{\Gamma^N}$ is the duality pairing between
$H^{-1/2}(\Gamma^N)$ and $H^{1/2}(\Gamma^N)$. The stabilization term
introduces artificial diffusion in the streamline direction and hence
enhances the stability of the method.

To guarantee the convergence of the SUPG method, the parameters
$\delta_K$ have to satisfy bounds depending on the mesh and on the data
of \eqref{eq:cd}. One may require, for instance, that for any
$K\in\mathscr{T}_h$
\begin{align}
  \delta_K &\le \alpha\,
    \frac{h_K^2}{\varepsilon + h_K\,\|\bm b\|_{0,\infty,K}} ,
  \label{eq:ub}\\[2pt]
  \delta_K &\ge \frac{1}{\alpha}\,
    \frac{h_K}{\|\bm b\|_{0,\infty,K}}
  \qquad\text{if}\quad
  \frac{h_K\,\|\bm b\|_{0,\infty,K}}{\varepsilon} > \alpha ,
  \label{eq:lb}
\end{align}
where $h_K = \operatorname{diam}(K)$ and $\alpha>4/3$ is a fixed
constant independent of $K$ and $h$. Under these bounds and the
shape-regularity assumption
\begin{equation}\label{eq:shape}
  \frac{h_K}{\varrho_K}\le\sigma \qquad \forall\, K\in\mathscr{T}_h ,
\end{equation}
$\varrho_K$ being the diameter of the largest circle inscribed in $K$,
an error estimate of order $h$ in the SUPG norm holds for solutions
$u\in H^2(\Omega)$, see \cite{KP26}. We stress that
\eqref{eq:shape} is violated by the anisotropically adapted meshes
considered in this paper, so that this theory does not apply to them;
the parameters used below are computed by the models of
Section~\ref{s:gb} and the quality of the resulting solutions is
assessed numerically.

Among the various strategies for choosing $\delta_K$, see the
discussions in \cite{JK07} and \cite{KP26}, one
frequently uses the standard stabilization parameter
\begin{equation}\label{eq:std}
  \delta_K^{\mathrm{std}}
  = \frac{h_K^{\|}}{2\,\|\bm b\|_{0,\infty,K}}
    \left(\coth \mathrm{Pe}_K - \frac{1}{\mathrm{Pe}_K}\right),
  \qquad
  \mathrm{Pe}_K
  = \frac{h_K^{\|}\,\|\bm b\|_{0,\infty,K}}{2\,\varepsilon} ,
\end{equation}
where $h_K^{\|}$ is the diameter of $K$ in the direction of $\bm b$
evaluated at the barycentre of $K$, with
$h_K^{\|} := \operatorname{diam}(K)$ if the convection vanishes there.
The local P\'eclet number $\mathrm{Pe}_K$ decides whether the problem is
locally convection- or diffusion-dominated. The formula \eqref{eq:std}
generalizes a one-dimensional formula \cite{CGMZ76} giving a
nodally exact solution for constant data on a uniform division of
$\Omega$.

For outflow boundary layers an improved definition was introduced in
\cite{Kno09b} and further explored in \cite{Kno08}. With
the outflow Dirichlet boundary
$\Gamma^{\mathrm{out}} = \overline{\{\mathbf{x}\in\Gamma^D ;\
(\bm b\cdot\bm n)(\mathbf{x})>0\}}$ and
$\mathscr{G}_h = \{K\in\mathscr{T}_h ;\
K\cap\Gamma^{\mathrm{out}}\ne\emptyset\}$, it was shown in
\cite{Kno09b} that a piecewise constant function $\delta_0$ can be
constructed on $G_h = \bigcup_{K\in\mathscr{G}_h} K$ satisfying
$\int_{G_h} v_h + \delta_0\,\bm b\cdot\nabla v_h\,\mathrm{d}\mathbf{x}
= 0$ for all $v_h\in V_h$. In analogy to \eqref{eq:std} one then sets,
on any $K\in\mathscr{G}_h$,
\begin{equation}\label{eq:bnd}
  \delta_K^{\mathrm{bnd}}
  = \delta_0|_K
    \left(\coth \mathrm{Pe}_K - \frac{1}{\mathrm{Pe}_K}\right),
\end{equation}
which considerably reduces the unphysical values of $u_h$ along
$\Gamma^{\mathrm{out}}$. On the remaining cells
$K\in\mathscr{T}_h\setminus\mathscr{G}_h$ one sets
$\delta_K = \delta_K^{\mathrm{std}}$. The distinction between interior
cells and cells intersecting the outflow boundary is retained
throughout this paper: separate models are trained for the two groups.

% ---------------------------------------------------------------------
\subsection{Stabilization parameters by machine learning}\label{ss:ml}

The accuracy of the SUPG method can be significantly improved by
computing the parameters $\delta_K$ through the a~posteriori
optimization approach of \cite{JKS11}. Denoting by
$\delta_h$ the piecewise constant function with
$\delta_h|_K = \delta_K$, and by $D_h\subset L^\infty(\Omega)$ the set
of admissible such functions, determined for instance by requiring
\eqref{eq:ub} and \eqref{eq:lb}, every $\delta_h\in D_h$ determines a
unique solution $u_h(\delta_h)$ of \eqref{eq:supg}. Given a target
functional $I_h$ measuring the quality of $u_h$, one minimizes
$\Phi(\delta_h) := I_h(u_h(\delta_h))$ over $D_h$, a constrained
nonlinear optimization problem whose solution we denote by
$\delta_K^{\mathrm{opt}}$.

The success of this approach depends on the target functional, whose
construction is in general difficult. It was therefore proposed in
\cite{KP26} to use the optimization only in a training phase,
on a set of problems \eqref{eq:cd} for which an accurate approximation
$\tilde u_h$ of the solution is available -- either prescribed together
with the data, or computed by a method satisfying the discrete maximum
principle, such as the algebraic flux correction schemes of
\cite[Chapter~10]{BJK25}. The target functional
can then simply measure the distance of the SUPG solution to
$\tilde u_h$. The optimization is expensive, but it is performed once;
on a new problem the parameter is obtained from a trained model.

The quantities from which the parameter is predicted must be cheaply
computable. In \cite{KP26} they were extracted from two
discrete solutions computed in advance: the SUPG solution
$u_h^{\mathrm{SUPG}}$ with the standard parameter \eqref{eq:std}, and
the solution $u_h^{\mathrm{Tabata}}$ of the upwind scheme of
\cite{Tabata77}, the first upwind finite element discretization
satisfying the discrete maximum principle and, according to the
numerical studies in \cite{BJK25}, more accurate
than the linear upwind methods developed later. On a cell
$K\in\mathscr{T}_h$ one computes
{\scriptsize
\begin{equation}\label{eq:loc}
  \|\nabla u_h^{\mathrm{SUPG}}\|_{L^\infty(K)}
  \qquad\text{and}\qquad
  \|u_h^{\mathrm{SUPG}} - u_h^{\mathrm{Tabata}}\|_{L^\infty(\Delta_K)},
  \qquad
  \Delta_K = \bigcup\{\widetilde K\in\mathscr{T}_h ;\
  \widetilde K\cap K\ne\emptyset\} ,
\end{equation}}
the former locating the layer regions and the latter the spurious
oscillations. Together with $\varepsilon$,
$\|\bm b\|_{L^\infty(K)}$ and the diameters $h_K^{\|}$ and
$h_K^{\perp}$ of $K$ in the direction of $\bm b$ and orthogonal to it,
these are the quantities available to the model. Scaling arguments
given in \cite{KP26} show that $\delta_K^{\mathrm{opt}}$
cannot depend on them arbitrarily; a permissible dependence is
\begin{equation}\label{eq:dep}
  \delta_K^{\mathrm{opt}}
  = \frac{(h_K^{\|})^2}{\varepsilon}\;
    \xi\!\left(
      \frac{h_K^{\|}\,\|\bm b\|_{L^\infty(K)}}{\varepsilon},\;
      \frac{h_K^{\perp}}{h_K^{\|}},\;
      \frac{h_K^{\|}\,\|\nabla u_h^{\mathrm{SUPG}}\|_{L^\infty(K)}}
           {u_K^{\mathrm{diff}}},\;
      \frac{\|u_h^{\mathrm{SUPG}}
            - u_h^{\mathrm{Tabata}}\|_{L^\infty(\Delta_K)}}
           {u_K^{\mathrm{diff}}}
    \right),
\end{equation}
where $u_K^{\mathrm{diff}}
= \max_{\overline\Omega} u_h^{\mathrm{Tabata}}
- \min_{\overline\Omega} u_h^{\mathrm{Tabata}}$. The particular form
considered in \cite{KP26} for interior cells
$K\in\mathscr{T}_h\setminus\mathscr{G}_h$ was
\begin{equation}\label{eq:xi-int}
  \delta_K^{\mathrm{opt}}
  = \delta_K^{\mathrm{std}}\;
    \xi^{\mathrm{int}}\!\left(
      \frac{h_K^{\perp}}{h_K^{\|}},\;
      \frac{h_K^{\|}\,\|\nabla u_h^{\mathrm{SUPG}}\|_{L^\infty(K)}}
           {u_K^{\mathrm{diff}}},\;
      \frac{\|u_h^{\mathrm{SUPG}}
            - u_h^{\mathrm{Tabata}}\|_{L^\infty(\Delta_K)}}
           {u_K^{\mathrm{diff}}}
    \right),
\end{equation}
and for cells $K\in\mathscr{G}_h$ intersecting the outflow boundary
\begin{equation}\label{eq:xi-bnd}
  \delta_K^{\mathrm{opt}}
  = \delta_K^{\mathrm{bnd}}\;
    \xi^{\mathrm{bnd}}\!\left(
      \frac{h_K^{\perp}}{h_K^{\|}},\;
      \frac{h_K^{\|}\,\|\nabla u_h^{\mathrm{SUPG}}\|_{L^\infty(K)}}
           {u_K^{\mathrm{diff}}},\;
      \frac{\|u_h^{\mathrm{SUPG}}
            - u_h^{\mathrm{Tabata}}\|
            _{L^\infty(\widetilde\Delta_K)}}
           {u_K^{\mathrm{diff}}},\;
      \angle\bm b_K
    \right),
\end{equation}
with $\widetilde\Delta_K = \bigcup\{\widetilde K\in\mathscr{T}_h ;\
\widetilde K\cap K\cap\Gamma^{\mathrm{out}}\ne\emptyset\}$ and
$\angle\bm b_K$ a measure of the angle between $\bm b$ and the normal
vector to $\Gamma^{\mathrm{out}}$. Prescribing the factors
$\delta_K^{\mathrm{std}}$ and $\delta_K^{\mathrm{bnd}}$ in
\eqref{eq:xi-int} and \eqref{eq:xi-bnd} lets the model learn only a
correction to a known reference value, the dependence on the local
P\'eclet number being carried by that value.

The mappings $\xi^{\mathrm{int}}$ and $\xi^{\mathrm{bnd}}$ were realized
in \cite{KP26} as neural networks, namely as a
multilayer perceptron with an encoder lifting the input to $256$
dimensions, two attention gates and two output heads.

This approach was studied for unstructured meshes and extended to
anisotropically adapted meshes in \cite{KP26-1}. There
the three inputs of \eqref{eq:xi-int} turned out to be insufficient on
stretched cells, and the input of the interior model was enlarged to
nine local quantities, namely $\mathrm{Pe}_K$, $h_K^{\|}$,
$h_K^{\perp}$, the values of $u_h^{\mathrm{SUPG}}$ at the three
vertices of $K$, and the norms
$\|\nabla u_h^{\mathrm{SUPG}}\|_{L^\infty(K)}$,
$\|u_h^{\mathrm{SUPG}}-u_h^{\mathrm{Tabata}}\|_{L^\infty(\Delta_K)}$ and
$\|\nabla(u_h^{\mathrm{SUPG}}-u_h^{\mathrm{Tabata}})\|_{L^\infty(\Delta_K)}$.
The cells intersecting the outflow boundary proved more difficult: the
same architecture did not approximate $\delta_K^{\mathrm{opt}}$
sufficiently accurately even with an enlarged feature set, the boundary
behaviour depending on more local quantities and on interactions between
them which are not known a~priori. Twelve inputs were used there, the
P\'eclet number being replaced by $\angle\bm b_K$ and three interactive
features being added, and the multilayer perceptron was replaced by a
tabular Transformer in the spirit of \cite{gorishniy2021revisiting}, whose
self-attention mechanism learns the relevant interactions during
training. These two models are the reference against which the approach
of the present paper is compared in Section~\ref{s:compare}.
\section{Stabilization parameters by gradient boosting}\label{s:gb}

The approach recalled in Section~\ref{ss:ml} computes the stabilization
parameter from a small number of local quantities by a neural network.
On meshes obtained by anisotropic adaptation the cells are strongly
stretched and their aspect ratios vary over several orders of magnitude
across the mesh, and the accuracy of the predicted parameter then
deteriorates. In this section we describe a different realization of
the same idea: the learning target is redefined, the set of local
quantities is enlarged, and the regression itself is carried out by
gradient boosted regression trees. The three modifications are
described in Sections~\ref{ss:target}--\ref{ss:model}; the training
protocol and the achieved accuracy follow in
Sections~\ref{ss:training} and~\ref{ss:testacc}.

% ---------------------------------------------------------------------
\subsection{The learning target}\label{ss:target}

In \cite{KP26} the stabilization parameter was written in the
multiplicative form
\begin{equation}\label{eq:mult}
  \delta_K^{\mathrm{opt}}
  = \delta_K^{\mathrm{std}}\,
    \xi^{\mathrm{int}}(\,\cdot\,),
\end{equation}
and the neural network was trained to approximate the correction factor
$\xi^{\mathrm{int}}$, the dependence on the local P\'eclet number being
carried by the factor $\delta_K^{\mathrm{std}}$ defined in
\eqref{eq:std}. Here we instead learn the parameter itself, on a
logarithmic scale, i.e.\ the target is
\begin{equation}\label{eq:target}
  y_K = \log_{10}\delta_K^{\mathrm{opt}} .
\end{equation}
The optimized parameters $\delta_K^{\mathrm{opt}}$ are obtained exactly
as before, by the a~posteriori optimization procedure of
\cite{JKS11} applied with the initial guess \eqref{eq:std}
and its modification \eqref{eq:bnd} along outflow Dirichlet boundaries;
no change was made to the way the training data are generated.

Two reasons motivate \eqref{eq:target}. First, on anisotropic meshes
$\delta_K^{\mathrm{opt}}$ varies over more than seven orders of
magnitude, so that a regression carried out on the parameter itself is
dominated by the few cells with the largest values, whereas on the
logarithmic scale the relative accuracy is treated uniformly across the
mesh. Second, the factor $\delta_K^{\mathrm{std}}$ in \eqref{eq:mult} is
tied to the isotropic cell diameter $h_K^{\|}$; on strongly stretched
cells it is no longer an accurate reference value, and prescribing it as
a multiplicative factor constrains the prediction more than it helps.
The quantity $\delta_K^{\mathrm{std}}$ is therefore retained, but as one
of the inputs of the model rather than as a prescribed factor, so that
its influence is determined during training.

Cells with $\delta_K^{\mathrm{opt}} < 10^{-6}$ are excluded from the
training data, the target \eqref{eq:target} being meaningless for
vanishing parameters. These are diffusion-dominated cells in which the
Galerkin discretization is already accurate; in the computations of
Sections~\ref{s:compare} and~\ref{s:further} the value
\eqref{eq:std} is used on such cells.

% ---------------------------------------------------------------------
\subsection{Input features}\label{ss:features}

All quantities entering the model are computable at a cost negligible
in comparison with the solution of the discrete problem. They are
derived from the data of \eqref{eq:cd}, from the geometry of the mesh
cell, and from the two cheap finite element solutions
$u_h^{\mathrm{SUPG}}$ and $u_h^{\mathrm{Tabata}}$ already introduced in
Section~\ref{ss:ml}. Every quantity is evaluated both on the cell $K$
and on the neighbouring cell $\widetilde K$ met first when following the
convection $\bm b$ upstream from the barycentre of $K$; the values
associated with $\widetilde K$ are marked by a tilde. Including the
upstream cell allows the model to distinguish, e.g., a cell lying inside
a layer from one lying just in front of it, without any coupling between
cells during training: each cell is treated as an independent sample.

The features are listed in Table~\ref{tab:features}. Besides the
directly available quantities $\delta_K^{\mathrm{std}}$,
$\mathrm{Pe}_K$ and the aspect ratio $h_K^{\perp}/h_K^{\|}$, two
products are formed which express the local behaviour of the SUPG
solution in units of the cell size,
\begin{equation}\label{eq:interactions}
  h_K^{\|}\,\|\nabla u_h^{\mathrm{SUPG}}\|_{L^\infty(K)}
  \qquad\text{and}\qquad
  h_K^{\|}\,\|R_h(u_h^{\mathrm{SUPG}})\|_{L^\infty(K)} ,
\end{equation}
where $R_h(u_h) = -\varepsilon\Delta_h u_h + \bm b\cdot\nabla u_h - f$
denotes the residual of \eqref{eq:cd}.
The first indicates whether $K$ lies in a layer, the second
whether the discrete solution fails to reproduce the equation locally.

\begin{table}[ht]
\centering
\caption{Input features of the two models. A tilde denotes the value on the
upstream neighbour $\widetilde K$ of $K$.}
\label{tab:features}
\footnotesize
\setlength{\tabcolsep}{2pt}
\renewcommand{\arraystretch}{0.85}
\begin{tabular}{@{}llcc@{}}
\hline
& quantity & interior & boundary\\
\hline
$\delta_K^{\mathrm{std}}$
& standard stabilization parameter \eqref{eq:std}
& $\bullet$ & $\bullet$\\
$\mathrm{Pe}_K$, $\mathrm{Pe}_{\widetilde K}$
& local P\'eclet number \eqref{eq:std}
& $\bullet$ & $\bullet$\\
$h_K^{\perp}/h_K^{\|}$, $h_{\widetilde K}^{\perp}/h_{\widetilde K}^{\|}$
& aspect ratio in the convection frame
& $\bullet$ & $\bullet$\\
$h_K^{\|}\|\nabla u_h^{\mathrm{SUPG}}\|_{L^\infty(K)}$, resp.\ on $\widetilde K$
& scaled gradient, cf.\ \eqref{eq:interactions}
& $\bullet$ & $\bullet$\\
$h_K^{\|}\|R_h(u_h^{\mathrm{SUPG}})\|_{L^\infty(K)}$, resp.\ on $\widetilde K$
& scaled residual, cf.\ \eqref{eq:interactions}
& $\bullet$ & $\bullet$\\
$\|u_h^{\mathrm{SUPG}}-u_h^{\mathrm{Tabata}}\|_{L^2(K)}$, resp.\ on $\widetilde K$
& $L^2$ error of the two solutions
& $\bullet$ & $\bullet$\\
$\|u_h^{\mathrm{SUPG}}-u_h^{\mathrm{Tabata}}\|_{L^\infty(\Delta_K)}$, resp.\ on $\widetilde K$
& maximal error on the patch $\Delta_K$
& $\bullet$ & \\
$\angle\bm b_K$, $\angle\bm b_{\widetilde K}$
& angle between $\bm b$ and the normal to $\Gamma^{\mathrm{out}}$
& & $\bullet$\\
$n_K^{\partial}$
& number of vertices of $K$ lying on $\Gamma^{\mathrm{out}}$
& & $\bullet$\\
\hline
\end{tabular}
\end{table}

This gives thirteen features for interior cells and fourteen for
outflow boundary cells, in place of the three, respectively four, inputs
of \eqref{eq:xi-int} and \eqref{eq:xi-bnd}. The two features specific to
the boundary model describe how the cell meets the outflow boundary:
$n_K^{\partial}\in\{1,2\}$ distinguishes cells touching
$\Gamma^{\mathrm{out}}$ at a single vertex from those having a whole
edge on it, and $\angle\bm b_K$ measures the direction of the convection
relative to that boundary. Several further quantities
were available but were removed after an ablation in which their
omission left the accuracy on the validation data unchanged; in
particular the cell diameters $h_K^{\|}$ and $h_K^{\perp}$ themselves
are not used, only their ratio and the products
\eqref{eq:interactions}.

% ---------------------------------------------------------------------
\subsection{The regression model}\label{ss:model}

The mapping from the features of Table~\ref{tab:features} to the target
\eqref{eq:target} is approximated by an ensemble of regression trees
built by gradient boosting \cite{Friedman2001}.
Starting from a constant prediction, trees are added one at a time, each
fitted to the negative gradient of the loss at the current prediction,
and the prediction is updated by the new tree scaled by a learning rate.
The mean absolute error is used as the loss, which limits the influence
of the cells whose optimized parameter deviates most strongly from the
prevailing behaviour. We use the histogram-based variant introduced in
\cite{Ke2017}, in which the continuous features are discretized into
bins before the trees are grown, so that the training cost is
essentially linear in the number of cells; the implementation is that of
\cite{Pedregosa2011}.

The same model and the same hyperparameters are used for interior and
for boundary cells, only the input dimension differing; two separate
models are trained. Their configuration is given in
Table~\ref{tab:hyper}. The number of boosting iterations is not fixed
in advance but determined by early stopping.

\begin{table}[ht]
\centering
\caption{Configuration of the gradient boosting models.}
\label{tab:hyper}
\begin{tabular}{lcc}
\hline
Hyperparameter & interior & boundary\\
\hline
Loss                          & \multicolumn{2}{c}{mean absolute error}\\
Maximum number of iterations  & 1200   & 600\\
Learning rate                 & 0.03   & 0.05\\
Maximum number of leaves      & \multicolumn{2}{c}{63}\\
Maximum tree depth            & \multicolumn{2}{c}{unlimited}\\
Minimum samples per leaf      & \multicolumn{2}{c}{40}\\
$L^2$ regularization          & \multicolumn{2}{c}{1.0}\\
Early stopping patience       & \multicolumn{2}{c}{30 iterations}\\
\hline
\end{tabular}
\end{table}

% ---------------------------------------------------------------------
\subsection{Training}\label{ss:training}

The training data were generated as described in Section~\ref{ss:ml},
from a set of problems of the form \eqref{eq:cd} discretized on
anisotropically adapted meshes. After the exclusion of the cells with
$\delta_K^{\mathrm{opt}} < 10^{-6}$ this yields $666\,819$ interior
cells and $30\,832$ outflow boundary cells. Each set is divided into
training, validation and test parts in the ratio $81:9:10$; the
validation part is used for early stopping and for the ablation
mentioned in Section~\ref{ss:features}, and the test part is used only
for the evaluation reported below. All results were obtained with a
fixed random seed.

% ---------------------------------------------------------------------
\subsection{Accuracy of the predicted parameter}\label{ss:testacc}

Table~\ref{tab:compare} reports the accuracy achieved on the test data, for
the interior and the boundary model, and for the corresponding models of
\cite{KP26-1}. The errors are those of the target
\eqref{eq:target}, i.e.\ of $\log_{10}\delta_K$; in addition the
proportion of cells whose predicted parameter differs from
$\delta_K^{\mathrm{opt}}$ by more than $10\,\%$ in relative terms is
given.

An improvement of the regression accuracy does not by itself imply a
better approximate solution, since the SUPG solution depends on the
stabilization parameter only weakly in large parts of the domain. The
quality of the resulting solutions is therefore assessed separately in
Section~\ref{s:compare}.

% ---------------------------------------------------------------------
\subsection{Post-processing along outflow boundaries}\label{ss:post}

After the SUPG solution has been computed with the predicted
parameters, the post-processing step of \cite{KP26-1} is
applied on the cells $K\in\mathscr{G}_h$ intersecting the outflow
Dirichlet boundary. The Tabata solution $u_h^{\mathrm{Tabata}}$, which
satisfies the discrete maximum principle, serves as a reference: on any
cell $K\in\mathscr{G}_h$ on which $u_h^{\mathrm{SUPG}}$ exhibits an
overshoot with respect to $u_h^{\mathrm{Tabata}}$, the predicted
parameter is multiplied by a factor of $10$ and the discrete problem is
solved again. The procedure is repeated until no overshoots remain or
until five iterations have been performed.
\section{Comparison with the neural network approach}\label{s:compare}

In this section the stabilization parameters $\delta_K^{\mathrm{GB}}$
predicted by the models of Section~\ref{s:gb} are compared with the
parameters $\delta_K^{\mathrm{NN}}$ obtained by the neural networks of
\cite{KP26-1}. Both are used in the SUPG discretization
\eqref{eq:supg} on the same anisotropically adapted meshes, so that the
comparison isolates the effect of the predicted parameter. The meshes
were generated by the ANGENER software \cite{angener} using the
anisotropic mesh adaptation algorithm of \cite{Dol98,
DF04}, starting from an isotropic triangulation and the
corresponding SUPG solution with the standard parameter \eqref{eq:std};
the resulting meshes contain strongly stretched cells along the interior
and boundary layers. Neither of the two problems considered here was
used to generate training data.

As in \cite{KP26-1}, the quality of the discrete solutions is
measured by the magnitudes of the undershoots and overshoots
\begin{equation}\label{eq:mingmaxg}
  \min\nolimits_{\mathrm g} = -\min_{\overline\Omega} u_h ,
  \qquad
  \max\nolimits_{\mathrm g} = \max_{\overline\Omega} u_h - 1 ,
\end{equation}
which are non-negative whenever the exact solution attains values in
$[0,1]$ only, and which vanish for a solution respecting the bounds of
the continuous problem.

% ---------------------------------------------------------------------
\subsection{The Hemker problem}\label{ss:cmp-hemker}

We first consider the benchmark problem introduced in
\cite{Hem96}, in the setting used in \cite{ACF+11} and in
\cite{KP26-1}.

\begin{example}\label{ex:hemker}
Problem \eqref{eq:cd} is considered with
\[
  \Omega = \bigl((-3,9)\times(-3,3)\bigr)
           \setminus \{(x,y)\in\mathbb{R}^2 ;\ x^2+y^2\le 1\} ,
\]
$\Gamma^N = ((-3,9)\times\{-3\}) \cup (\{9\}\times[-3,3])
\cup ((-3,9)\times\{3\})$, $\Gamma^D = \partial\Omega\setminus
\overline{\Gamma^N}$, $\varepsilon = 10^{-4}$, $\bm b = (1,0)^\top$,
$f=0$, $g=0$, and
\[
  u_b(-3,y) = 0 \quad \forall\, y\in(-3,3), \qquad
  u_b(x,y) = 1 \quad \forall\, (x,y)\in\mathbb{R}^2
  \text{ with } x^2+y^2 = 1 .
\]
\end{example}

The Dirichlet condition $u=0$ prescribed at $x=-3$ is transported by the
convection to the unit circle, where $u=1$ is prescribed. This creates
an exponential boundary layer on the upstream side of the circle, and
two interior layers starting at the top and the bottom of the circle and
following the flow field. The solution attains values in $[0,1]$ only,
cf.\ \cite[Theorem 2.21]{BJK25}, so that
\eqref{eq:mingmaxg} applies.

Following \cite{ACF+11}, the approximation of the interior layer
at $y=1$ is assessed along the cut $x=4$ by the width of the interval
$[y_0,y_1]$ on which the discrete solution falls from $0.9$ to $0.1$,
i.e.
\begin{equation}\label{eq:layerwidth}
  u_h(4,y) > 0.9 \quad \forall\, y\in(0,y_0), \qquad
  u_h(4,y) < 0.1 \quad \forall\, y\in(y_1,3) .
\end{equation}
For the reference solution of \cite{ACF+11}, computed with the
$Q_1$ finite element on a grid with $48\,252\,416$ degrees of freedom,
this width equals $0.0723$; we report the absolute value of the
difference between $y_1-y_0$ and this reference value.

\begin{figure}[t!]
\centerline{\includegraphics[width=0.7\textwidth]{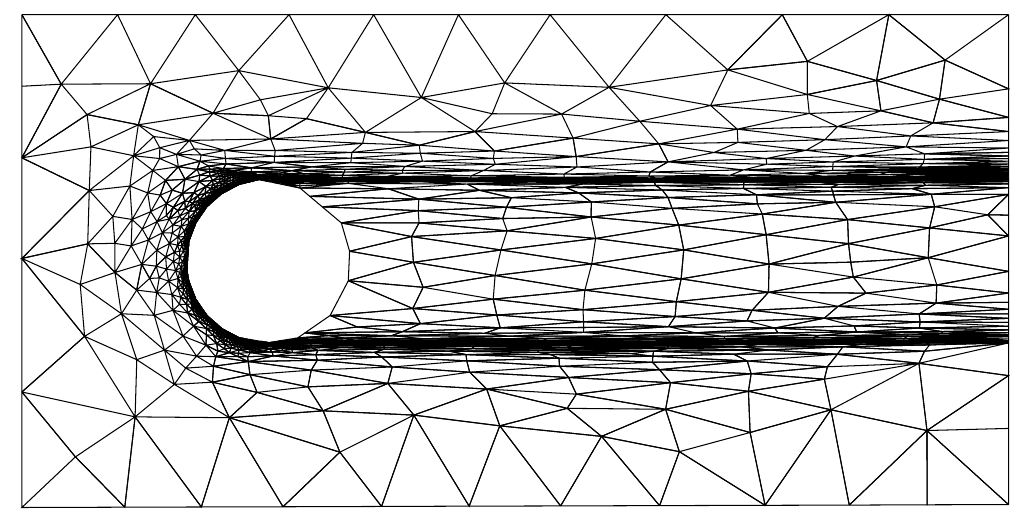}}
\caption{Example~\ref{ex:hemker}: triangulation obtained by anisotropic
mesh adaptation.}\label{fig:hemker-mesh}
\end{figure}

The adapted triangulation used here is shown in
Fig.~\ref{fig:hemker-mesh}; it contains 5166 cells.

\begin{figure}[t!]
    \centering

    \begin{minipage}[b]{0.48\textwidth}
        \centering
        \includegraphics[width=0.9\textwidth]{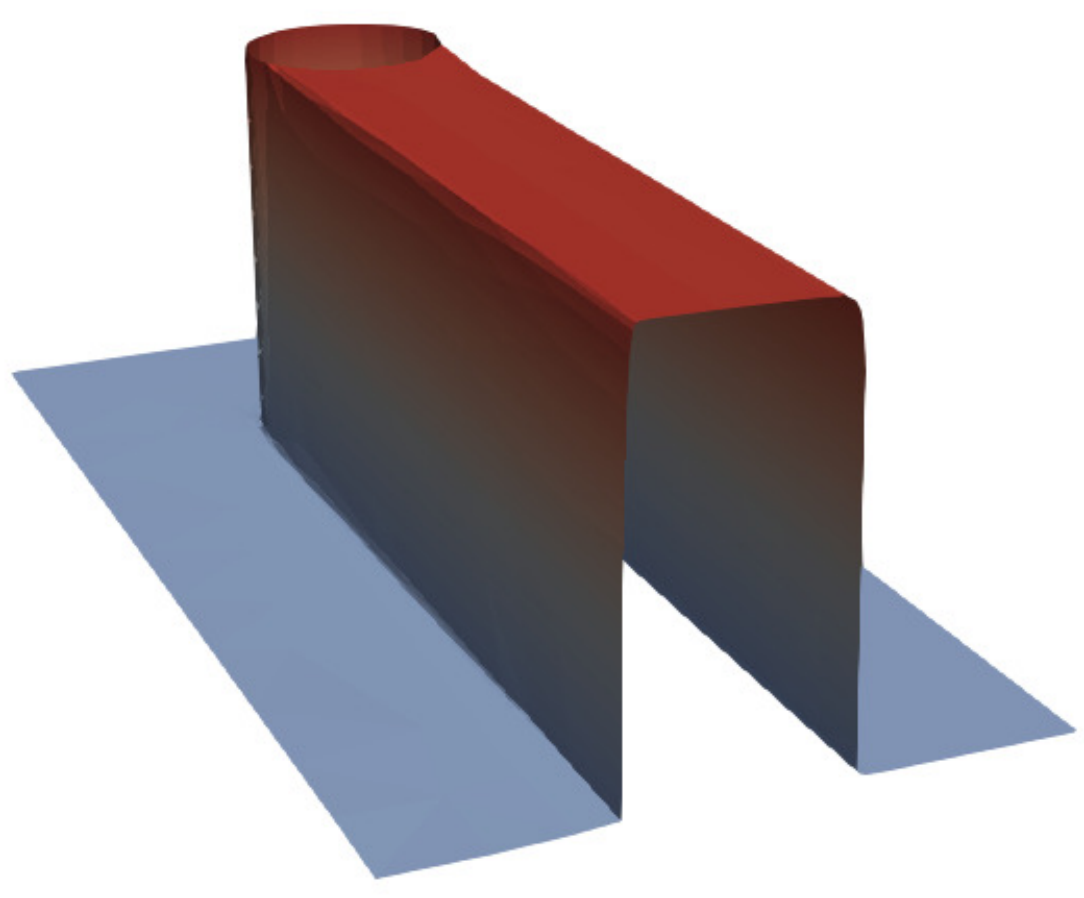}
        \par\vspace{2mm}
        $\delta_K^{\mathrm{NN}}$
    \end{minipage}
    \hfill
    \begin{minipage}[b]{0.48\textwidth}
        \centering
        \includegraphics[width=1\textwidth]{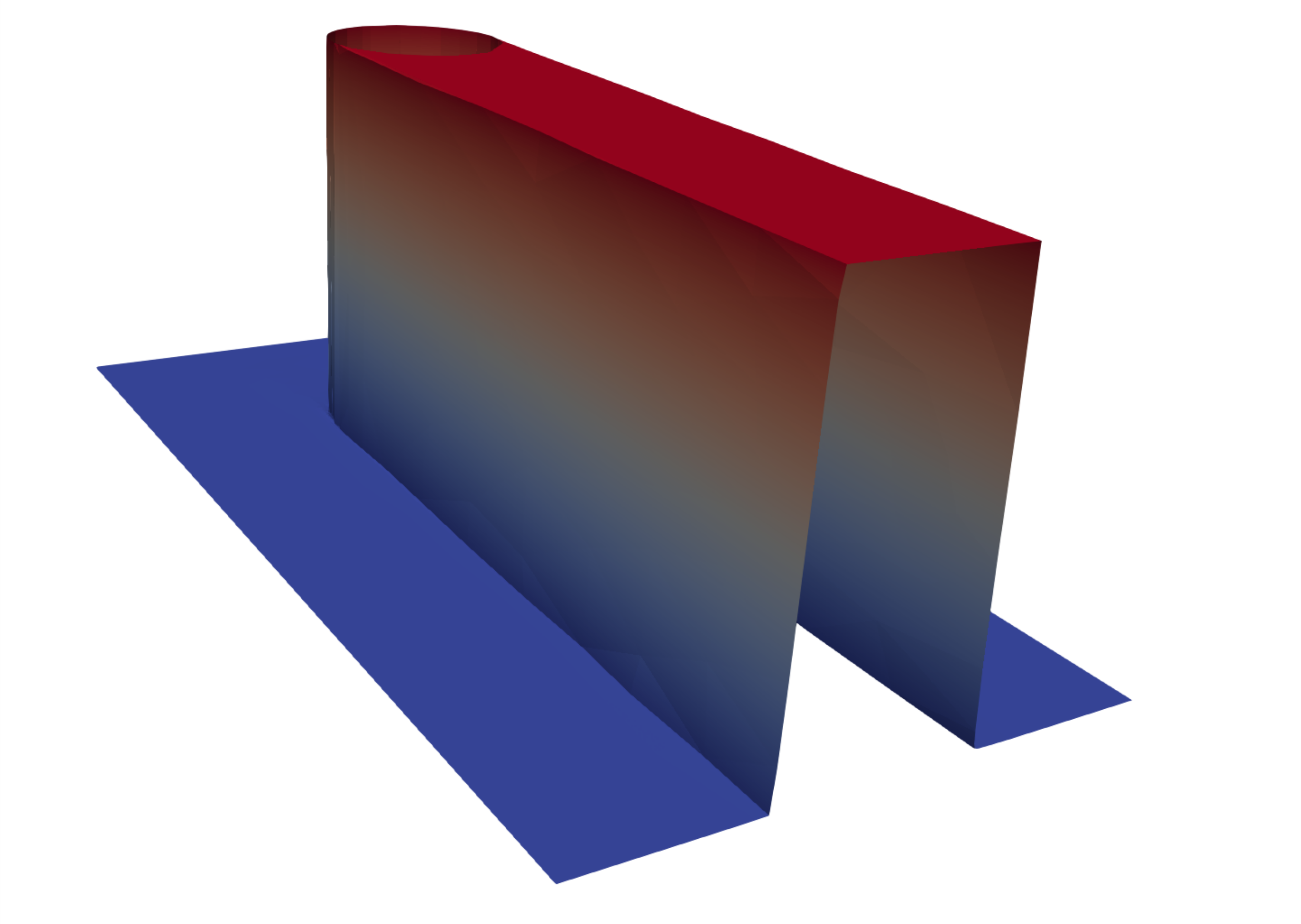}
        \par\vspace{2mm}
        $\delta_K^{\mathrm{GB}}$
    \end{minipage}

    \caption{Example~\ref{ex:hemker}: solutions of the SUPG method with
    $\delta_K^{\mathrm{NN}}$ (left) and $\delta_K^{\mathrm{GB}}$ (right)
    obtained on the mesh from Fig.~\ref{fig:hemker-mesh}.}
    \label{fig:hemker-sol}
\end{figure}

The corresponding solutions obtained with $\delta_K^{\mathrm{NN}}$ and
with $\delta_K^{\mathrm{GB}}$ are depicted in
Fig.~\ref{fig:hemker-sol}, and the quantities defined above are
collected in Table~\ref{tab:compare}.

Both approaches resolve the interior layers sharply on this mesh, and
the difference between them lies in the unphysical values. With
$\delta_K^{\mathrm{GB}}$ the undershoot is reduced by more than an order
of magnitude and the overshoot by an order of magnitude, while the error
of the layer width is at the same time reduced by more than a half. The
two effects usually compete: a larger stabilization parameter suppresses
the oscillations but smears the layer. That both quantities improve
simultaneously indicates that the gain does not come from a globally
larger amount of artificial diffusion, but from a better local
distribution of it.

% ---------------------------------------------------------------------
\subsection{A problem with an interior and two boundary layers}
\label{ss:cmp-hmm}

The second test problem is the one proposed in \cite{HMM86},
whose solution contains an interior layer and two exponential boundary
layers.

\begin{example}\label{ex:hmm}
Problem \eqref{eq:cd} is considered with $\Omega = (0,1)^2$,
$\Gamma^D = \partial\Omega$, $\Gamma^N = \emptyset$,
$\varepsilon = 10^{-8}$,
$\bm b = (\cos(-\pi/3), \sin(-\pi/3))^\top$, $f = 0$, and
\[
  u_b(x,y) =
  \begin{cases}
    0 & \text{for } x = 1 \text{ or } y \le 0.7,\\
    1 & \text{else.}
  \end{cases}
\]
\end{example}

\begin{figure}[t!]
\centerline{\includegraphics[width=0.5\textwidth]{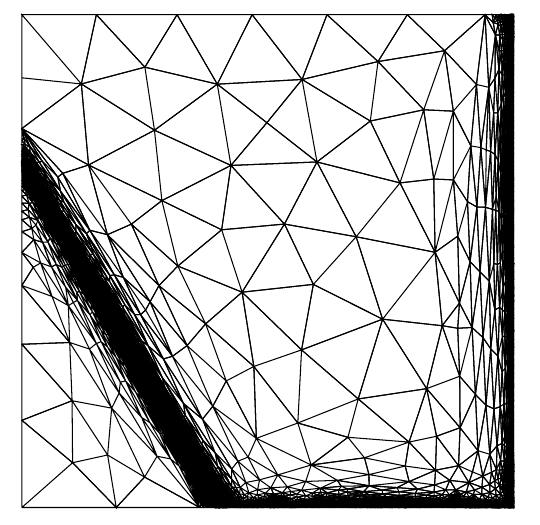}}
\caption{Example~\ref{ex:hmm}: triangulation obtained by anisotropic
mesh adaptation.}\label{fig:hmm-mesh}
\end{figure}

Here the diffusion is smaller by four orders of magnitude than in
Example~\ref{ex:hemker}, the convection is not aligned with the mesh
axes, and the discontinuity of the boundary data generates an interior
layer that has to be transported across the whole domain. The adapted
triangulation is shown in Fig.~\ref{fig:hmm-mesh} and contains 26844
cells.

\begin{figure}[t!]
    \centering

    \begin{minipage}[b]{0.48\textwidth}
        \centering
        \includegraphics[width=\textwidth]{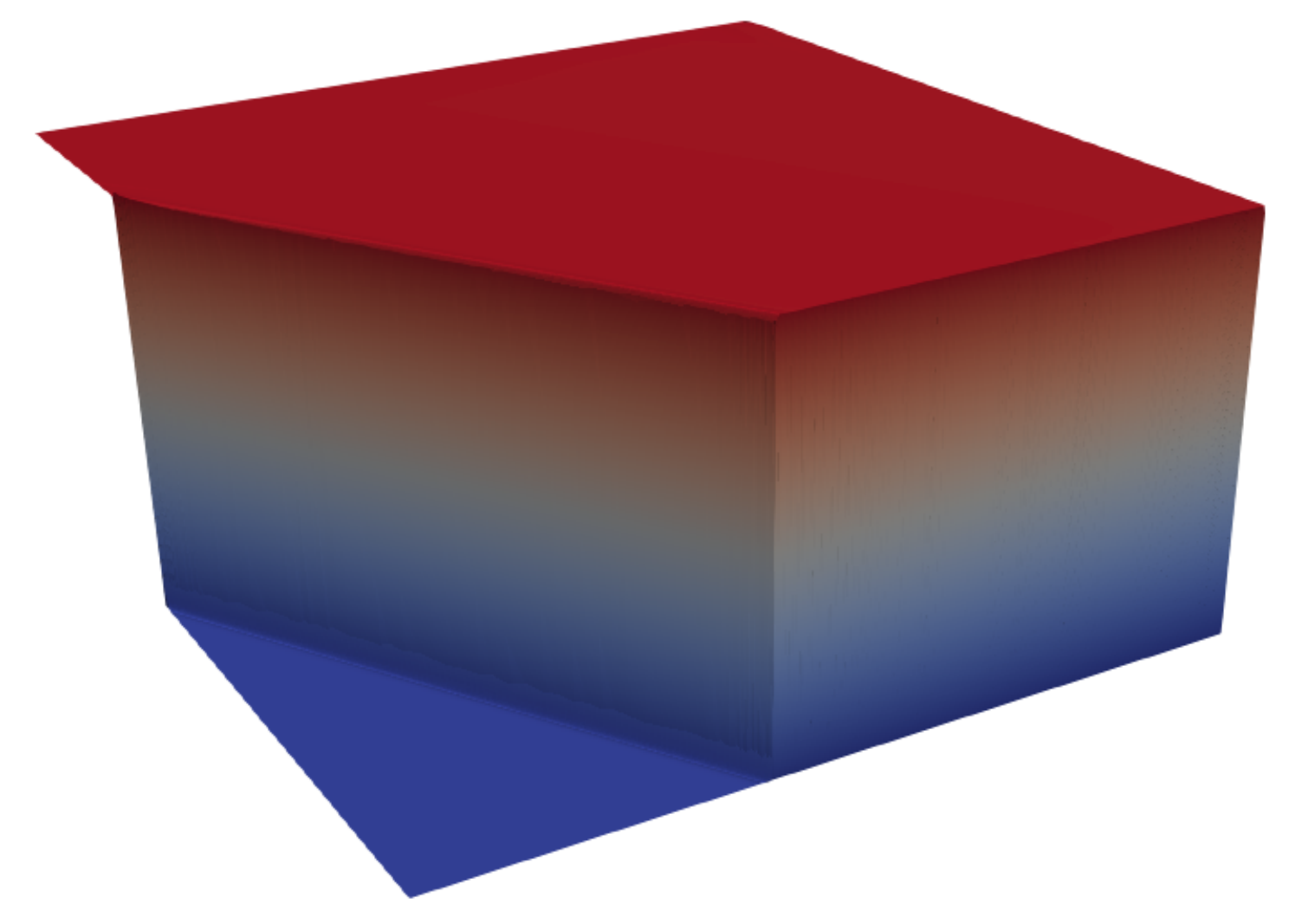}
        \par\vspace{2mm}
        $\delta_K^{\mathrm{NN}}$
    \end{minipage}
    \hfill
    \begin{minipage}[b]{0.48\textwidth}
        \centering
        \includegraphics[width=\textwidth]{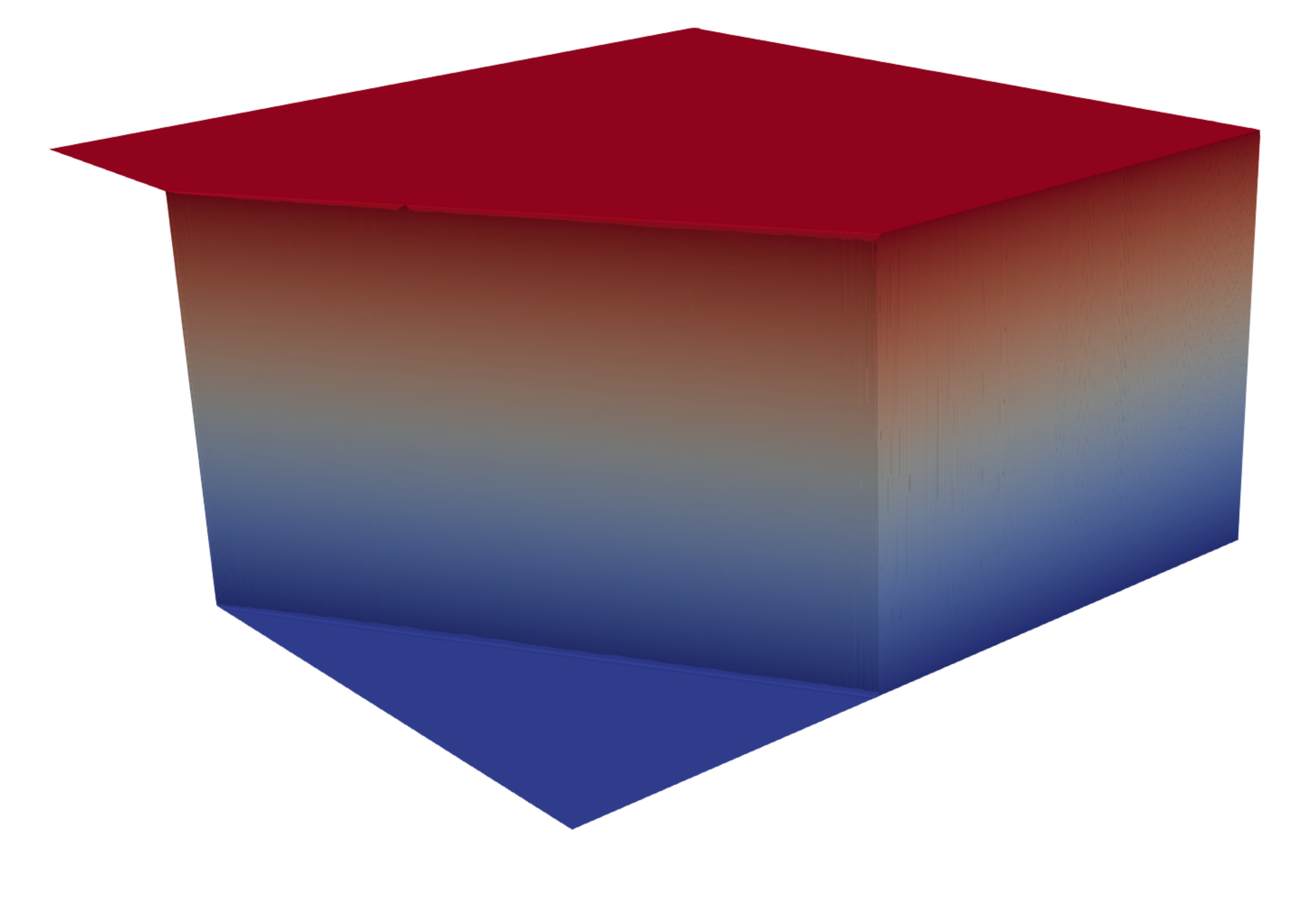}
        \par\vspace{2mm}
        $\delta_K^{\mathrm{GB}}$
    \end{minipage}
    
\caption{Example~\ref{ex:hmm}: solutions of the SUPG method with
$\delta_K^{\mathrm{NN}}$ (left) and $\delta_K^{\mathrm{GB}}$ (right)
obtained on the mesh from Fig.~\ref{fig:hmm-mesh}.}
\label{fig:hmm-sol}
\end{figure}

The computed solutions are shown in Fig.~\ref{fig:hmm-sol}. The
quantities \eqref{eq:mingmaxg} are again given in
Table~\ref{tab:compare}: the undershoot is reduced by a factor of about
three and a half and the overshoot by a factor of more than four. The
layer width \eqref{eq:layerwidth} is not defined for this problem, no
reference solution of comparable accuracy being available.

% ---------------------------------------------------------------------
\begin{table}[ht]
\centering
\caption{Examples~\ref{ex:hemker} and~\ref{ex:hmm}: undershoots and
overshoots \eqref{eq:mingmaxg} and, for Example~\ref{ex:hemker}, the
error of the interior layer width, for the SUPG solutions computed on
the anisotropically adapted meshes with the stabilization parameters
$\delta_K^{\mathrm{NN}}$ and $\delta_K^{\mathrm{GB}}$.}
\label{tab:compare}
\begin{tabular}{llcc}
\hline
& & $\delta_K^{\mathrm{NN}}$ & $\delta_K^{\mathrm{GB}}$\\
\hline
Example~\ref{ex:hemker}
  & $\min\nolimits_{\mathrm g}$ & 0.006047 & 0.000459\\
  & $\max\nolimits_{\mathrm g}$ & 0.002379 & 0.000199\\
  & error of the layer width    & 0.009677 & 0.003966\\
\hline
Example~\ref{ex:hmm}
  & $\min\nolimits_{\mathrm g}$ & 0.003800 & 0.001070\\
  & $\max\nolimits_{\mathrm g}$ & 0.014290 & 0.003385\\
\hline
\end{tabular}
\end{table}

% ---------------------------------------------------------------------

% ---------------------------------------------------------------------

\section{Further numerical examples}\label{s:further}

The two problems of Section~\ref{s:compare} are established benchmarks
for which reference solutions are available and against which the
neural network approach of \cite{KP26-1} has been
assessed. In this section we apply the models of Section~\ref{s:gb} to
three further problems, in order to illustrate the behaviour of the
predicted parameters in situations differing from those considered so
far: a right-hand side which does not vanish, a source term localized
in the interior of the domain, and a domain with a re-entrant corner.
For each of them the SUPG solution computed with the predicted
parameters $\delta_K^{\mathrm{GB}}$ is compared with the SUPG solution
computed with the standard parameter \eqref{eq:std} and its
modification \eqref{eq:bnd} along outflow Dirichlet boundaries, on the
same anisotropically adapted mesh.

Since no reference solutions of comparable accuracy are available for
these problems, the comparison is confined to the unphysical values in
the discrete solutions. For Example~\ref{ex:source} the solution of
\eqref{eq:cd} attains values in $[0,1]$ only, so that the quantities
\eqref{eq:mingmaxg} apply; for the remaining two examples the bounds
satisfied by the exact solution are not known a~priori and we report the
extrema of the discrete solutions themselves.

% ---------------------------------------------------------------------
\subsection{A constant source term}\label{ss:ex-source}

In the problems considered so far the right-hand side of \eqref{eq:cd}
vanished and the layers were generated by the boundary conditions
alone. The following example is of a different type: the solution is
driven by a constant source and grows along the streamlines, an
exponential boundary layer forming where the streamlines meet the
outflow boundary.

\begin{example}\label{ex:source}
Problem \eqref{eq:cd} is considered with $\Omega = (0,1)^2$,
$\Gamma^D = \partial\Omega$, $\Gamma^N = \emptyset$,
$\varepsilon = 10^{-8}$, $\bm b = (1,0)^\top$, $f = 1$ and $u_b = 0$.
\end{example}

Neglecting the diffusion, the solution satisfies
$\partial u/\partial x = 1$ along the streamlines and vanishes on the
inflow boundary $x=0$, so that $u\approx x$ in the interior of $\Omega$
and an exponential boundary layer forms at $x=1$, where the homogeneous
Dirichlet condition is prescribed. In particular the solution attains
values in $[0,1]$ only. The whole of the outflow boundary belongs to
$\Gamma^{\mathrm{out}}$, so that the boundary model of
Section~\ref{s:gb} is active along an entire side of the domain.

\begin{figure}[t!]
    \centering
    \begin{minipage}[b]{0.48\textwidth}
        \centering
        \includegraphics[width=\textwidth]{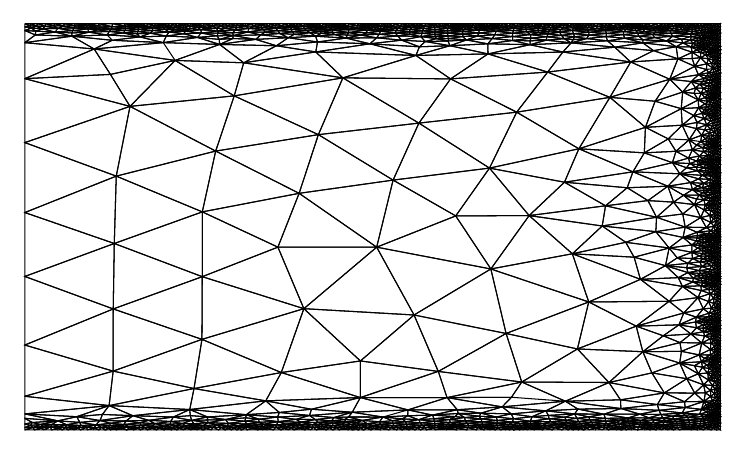}\\
        (a) Triangulation obtained by anisotropic mesh adaptation.
    \end{minipage}
    \hfill
    \begin{minipage}[b]{0.48\textwidth}
        \centering
        \includegraphics[width=\textwidth]{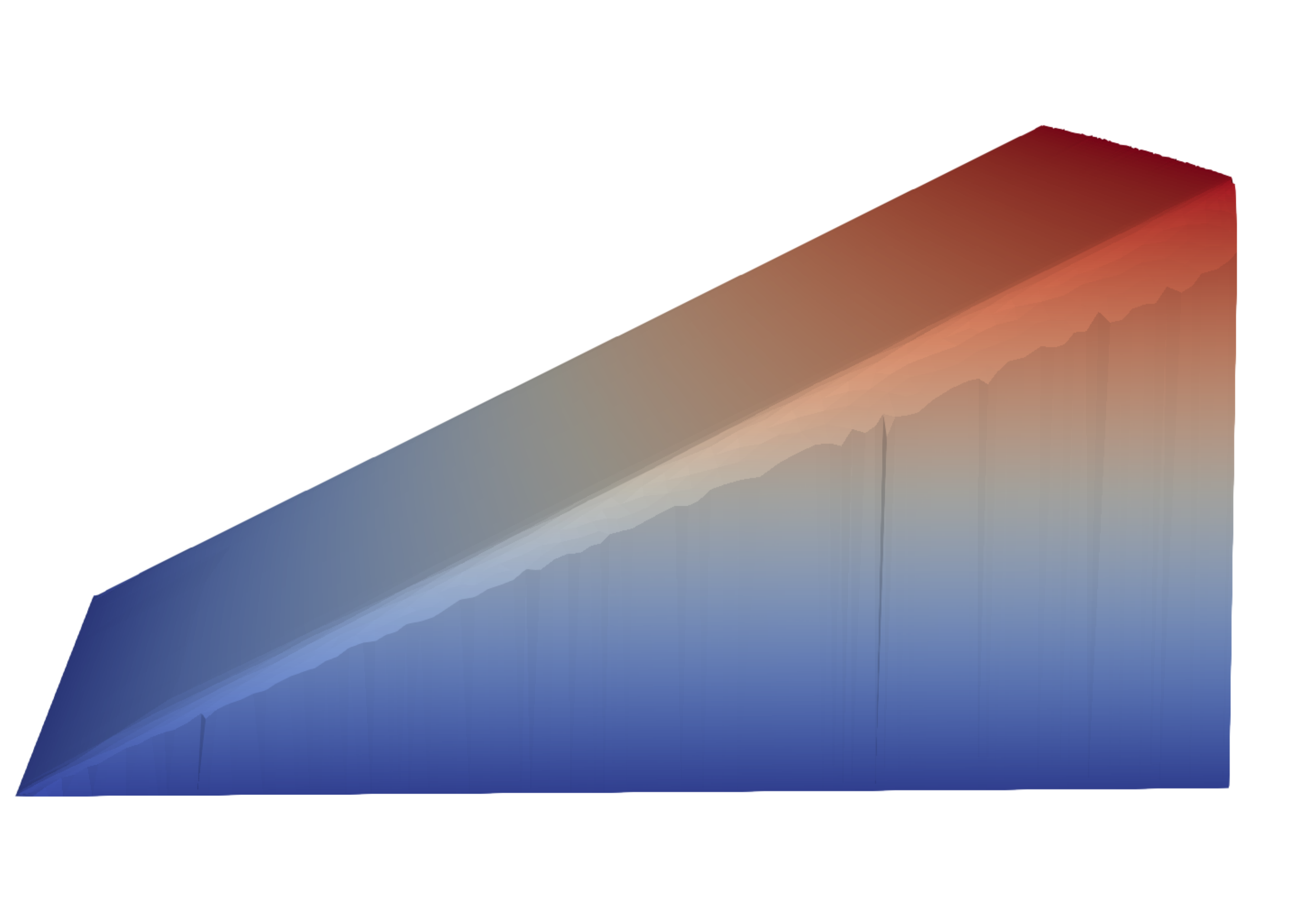}\\
        (b) Solution of the SUPG method with $\delta_K^{\mathrm{GB}}$.
    \end{minipage}
    \caption{Example~\ref{ex:source}: results obtained by anisotropic mesh adaptation.}
    \label{fig:ex55}
\end{figure}

The adapted triangulation is shown in Fig.~\ref{fig:ex55}(a) and
contains 3235 cells; the computed solution is depicted in
Fig.~\ref{fig:ex55}(b). The quantities \eqref{eq:mingmaxg} are
given in Table~\ref{tab:further}.

% ---------------------------------------------------------------------
\subsection{A localized source term}\label{ss:ex-localized}

In the next example the source term is supported in a square in the
interior of the domain and changes sign within it. The resulting
solution has features which are not generated by the boundary data at
all, and which are transported downstream from the support of $f$
towards the outflow boundary.

\begin{example}\label{ex:localized}
Problem \eqref{eq:cd} is considered with $\Omega = (0,1)^2$,
$\Gamma^D = \partial\Omega$, $\Gamma^N = \emptyset$,
$\varepsilon = 10^{-8}$, $\bm b = (1,0)^\top$, $u_b = 0$ and
\[
  f(x,y) =
  \begin{cases}
    -32\,(x-0.5)
      & \text{if } |x-0.5| < 0.25 \text{ and } |y-0.5| < 0.25,\\[2pt]
    0 & \text{otherwise.}
  \end{cases}
\]
\end{example}

The source is positive on the upstream half of the square and negative
on its downstream half. Along each streamline crossing the square the
solution therefore first increases and then decreases, and it leaves the
square with a profile which is subsequently transported unchanged to the
outflow boundary. Two interior layers form along the horizontal sides
$y = 0.25$ and $y = 0.75$ of the square and extend downstream to $x=1$;
these are the features the stabilization has to preserve.

\begin{figure}[t!]
    \centering
    \begin{minipage}[b]{0.48\textwidth}
        \centering
        \includegraphics[width=\textwidth]{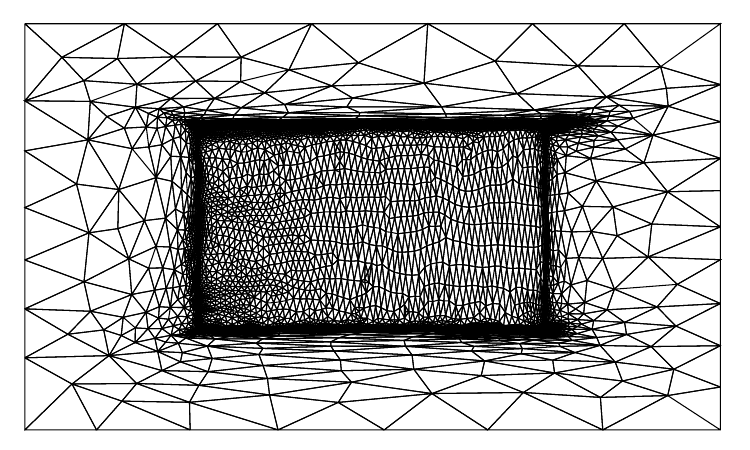}\\
        (a) Triangulation obtained by anisotropic mesh adaptation.
    \end{minipage}
    \hfill
    \begin{minipage}[b]{0.48\textwidth}
        \centering
        \includegraphics[width=\textwidth]{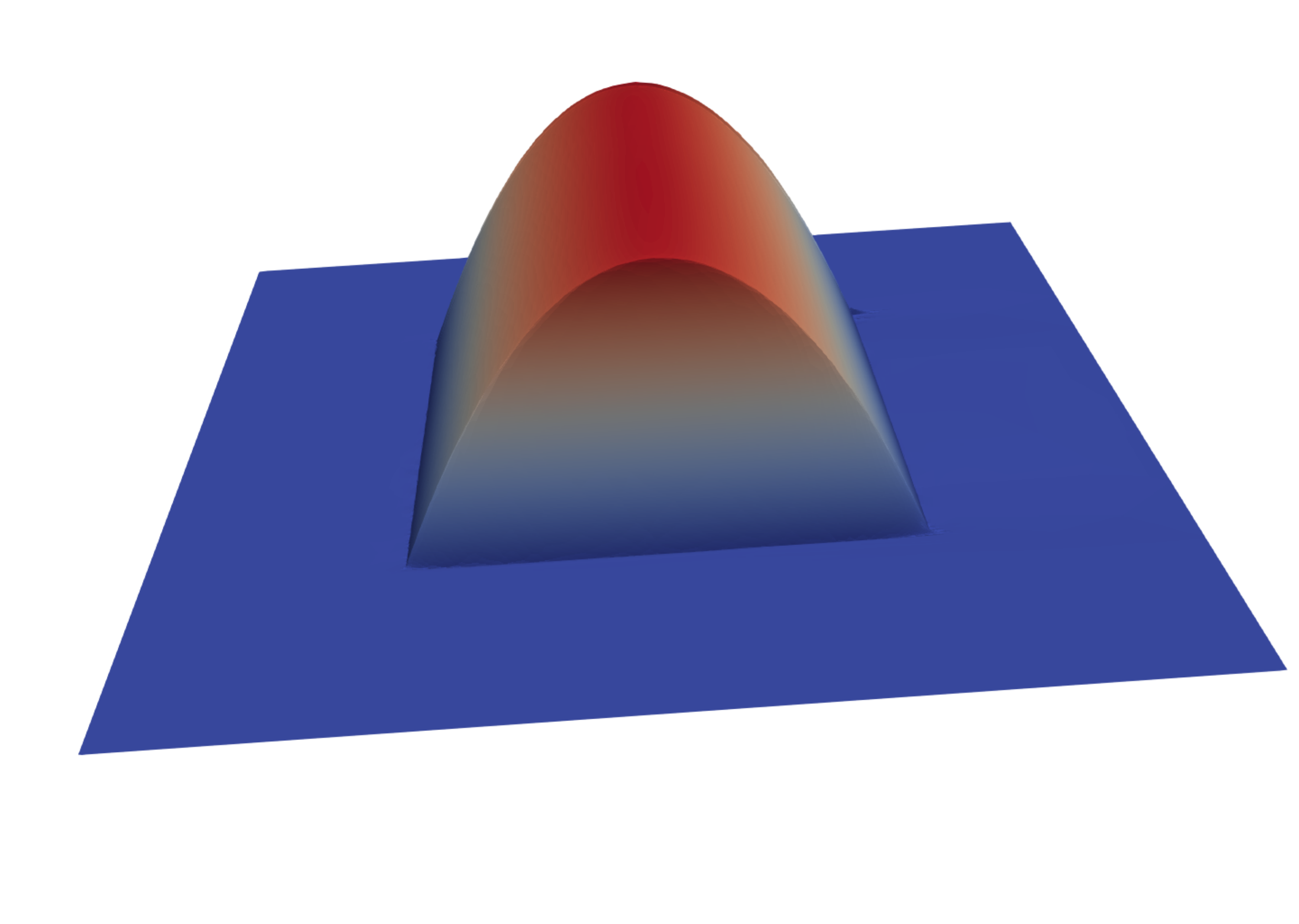}\\
        (b) Solution of the SUPG method with $\delta_K^{\mathrm{GB}}$.
    \end{minipage}
    \caption{Example~\ref{ex:localized}: results obtained by anisotropic
    mesh adaptation.}
    \label{fig:ex-loc}
\end{figure}

The adapted triangulation is shown in Fig.~\ref{fig:ex-loc}(a) and
contains 11893 cells; the computed solution is depicted in
Fig.~\ref{fig:ex-loc}(b), and the extrema of the discrete solutions are
given in Table~\ref{tab:further}.

% ---------------------------------------------------------------------
\subsection{A domain with a re-entrant corner}\label{ss:ex-lshape}

The last example is posed on an L-shaped domain. It differs from the
preceding ones in two respects: the convection is not aligned with the
mesh axes, and the boundary of the domain is not convex, so that the
solution of \eqref{eq:cd} is not in $H^2(\Omega)$ and the regularity
assumed in the error estimate of Section~\ref{ss:supg} is not
satisfied.

\begin{example}\label{ex:lshape}
Problem \eqref{eq:cd} is considered with
\[
  \Omega = (-1,1)^2 \setminus \bigl([0,1]\times[-1,0]\bigr),
\]
$\Gamma^N = (\{1\}\times(0,1]) \cup ((-1,1)\times\{1\})$,
$\Gamma^D = \partial\Omega\setminus\Gamma^N$,
$\varepsilon = 10^{-8}$, $\bm b = (1,\tfrac12)^\top$, $f = 1$, $g = 0$
and $u_b = 0$.
\end{example}

As in Example~\ref{ex:source} the solution grows along the streamlines,
but here the length of the streamline entering a given point depends on
the geometry of the domain, and the re-entrant corner at the origin
separates streamlines entering through the left boundary from those
passing above the excluded square. An interior layer therefore emanates
from the corner in the direction of $\bm b$. Part of the boundary is of
Neumann type, so that $\Gamma^{\mathrm{out}}$ consists here of the
segment of $\partial\Omega$ on which the convection points outwards and
the Dirichlet condition is prescribed.

\begin{figure}[t!]
    \centering
    \begin{minipage}[b]{0.48\textwidth}
        \centering
        \includegraphics[width=\textwidth]{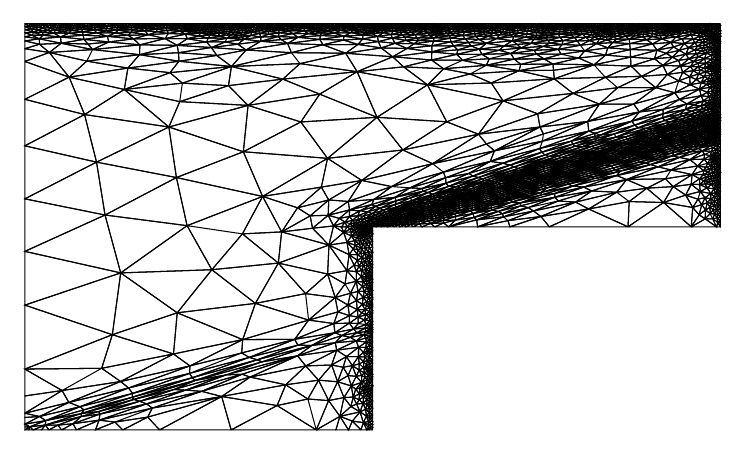}\\
        (a) Triangulation obtained by anisotropic mesh adaptation.
    \end{minipage}
    \hfill
    \begin{minipage}[b]{0.48\textwidth}
        \centering
        \includegraphics[width=\textwidth]{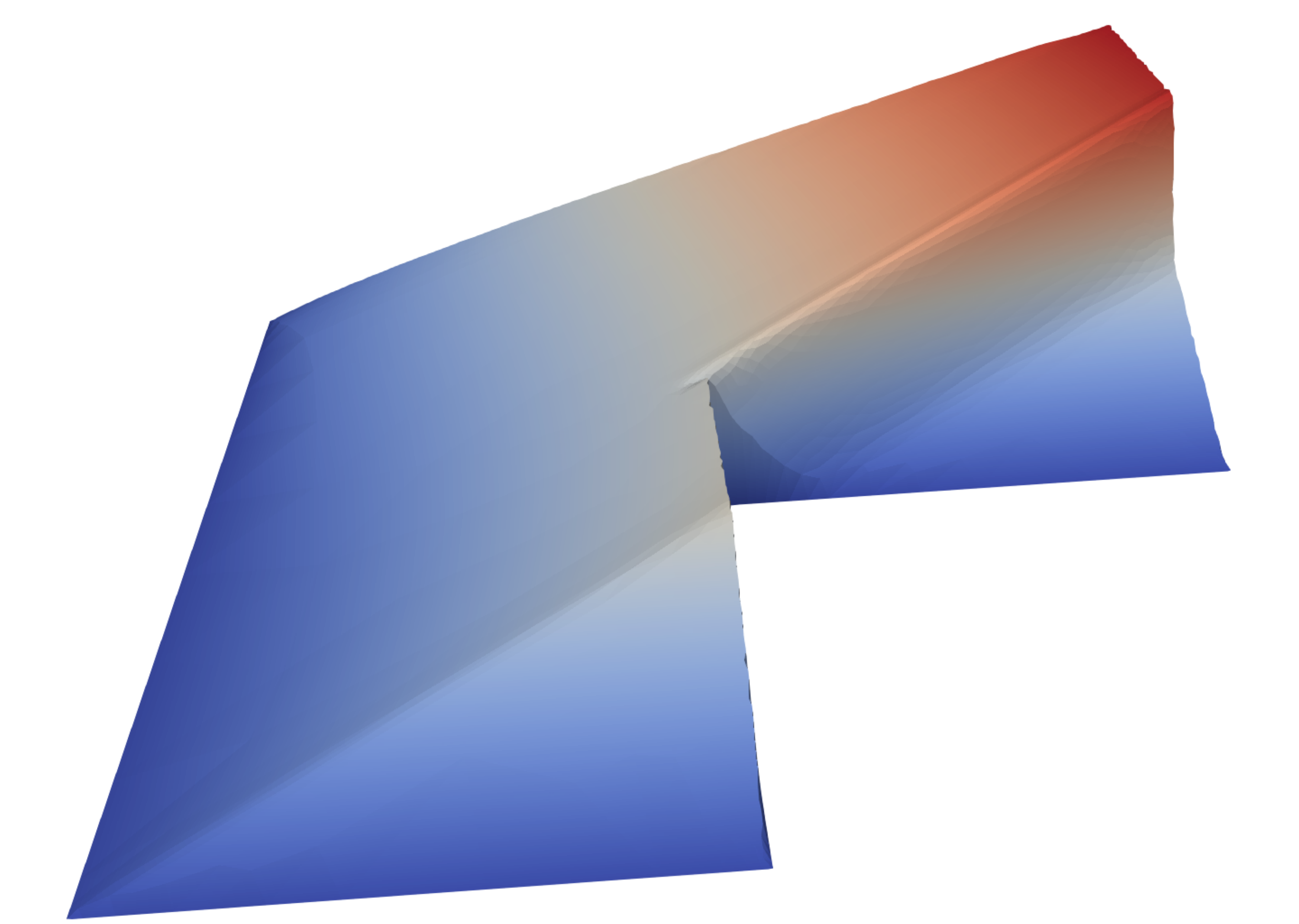}\\
        (b) Solution of the SUPG method with $\delta_K^{\mathrm{GB}}$.
    \end{minipage}
    \caption{Example~\ref{ex:lshape}: results obtained by anisotropic
    mesh adaptation.}
    \label{fig:ex-lshape}
\end{figure}

The adapted triangulation is shown in Fig.~\ref{fig:ex-lshape}(a) and
contains 4084; the computed solution is depicted in
Fig.~\ref{fig:ex-lshape}(b) and the extrema of the discrete solutions
are given in Table~\ref{tab:further}.

Altogether, the examples of this section indicate that the models of
Section~\ref{s:gb} predict useful stabilization parameters also for
problems whose solutions are generated by the right-hand side rather
than by the boundary conditions, and on domains which are not convex,
although neither situation is prominent in the problems on which the
models were trained.

% ---------------------------------------------------------------------
\begin{table}[ht]
\centering
\caption{Examples~\ref{ex:source}--\ref{ex:lshape}: extrema of the SUPG
solutions computed on the anisotropically adapted meshes with the
standard stabilization parameters $\delta_K^{\mathrm{std}}$ and with the predicted parameters
$\delta_K^{\mathrm{GB}}$.}
\label{tab:further}
\begin{tabular}{llcc}
\hline
& & $\delta_K^{\mathrm{std}}$
  & $\delta_K^{\mathrm{GB}}$\\
\hline
Example~\ref{ex:source}
  & $\min\nolimits_{\mathrm g}$ & 0& 0\\
  & $\max\nolimits_{\mathrm g}$ & 1.225& 1.018\\
\hline
Example~\ref{ex:localized}
  & $\min_{\overline\Omega} u_h$ & -0.124& -0.024\\
  & $\max_{\overline\Omega} u_h$ &1.100 & 1.005\\
\hline
Example~\ref{ex:lshape}
  & $\min_{\overline\Omega} u_h$ & 0& 0\\
  & $\max_{\overline\Omega} u_h$ & 1.325& 1.000\\
\hline
\end{tabular}
\end{table}

\section{Discussion}\label{s:disc}

The results of Sections~\ref{s:compare} and~\ref{s:further} show that
the stabilization parameters predicted by the gradient boosting models
lead, on anisotropically adapted meshes, to discrete solutions in which
the unphysical values are substantially smaller than those obtained with
the neural network approach of \cite{KP26-1}, while the
interior layers are approximated at least as sharply. It is worth
discussing which of the three modifications introduced in
Section~\ref{s:gb} this improvement can be attributed to, and what the
limitations of the resulting method are.

Three changes were made simultaneously: the learning target, the set of
input features, and the regression model. They are not independent. The
enlarged feature set of Section~\ref{ss:features} contains quantities
evaluated on the upstream neighbour of each cell and products of cell
diameters with local norms of the discrete solution, and the relevant
interactions between them are not known a~priori; a model able to
represent such interactions without their being prescribed is therefore
required, which was the reason for adopting an ensemble of regression
trees. Conversely, the logarithmic target of Section~\ref{ss:target} is
natural for a model whose loss is evaluated pointwise, the optimized
parameter varying over more than seven orders of magnitude on these
meshes. In our experience the three changes support each other, and we
do not claim that any one of them alone accounts for the improvement.

The role played by the standard value $\delta_K^{\mathrm{std}}$
deserves a comment. In \eqref{eq:xi-int} and \eqref{eq:xi-bnd} it is
prescribed as a multiplicative factor, so that the model learns a
correction to a known quantity and the dependence on the local P\'eclet
number is carried analytically. Here it enters instead as one input
among others. The advantage is that the model is not forced to a
standard value; the price is that the scaling of the parameter with the mesh and
the data is learned from the training data rather than imposed. On the
problems considered here this exchange is favourable, but it makes the
behaviour of the model outside the range of the training data less
predictable: a tree ensemble is piecewise constant and its predictions
saturate beyond the range of the features seen during training, whereas
the form \eqref{eq:xi-int} extrapolates through $\delta_K^{\mathrm{std}}$
by construction. The features of Table~\ref{tab:features} are, however,
scale-invariant or normalized quantities, and the aspect ratios and
P\'eclet numbers occurring in the training data already span the ranges
generated by anisotropic mesh adaptation, so that this limitation was
not felt in the computations reported above.

The examples of Section~\ref{s:further} add a further observation. In
all three of them the right-hand side of \eqref{eq:cd} does not vanish,
the solution is generated by the source term rather than by the boundary
data, and the dominant defect of the SUPG method with the standard
parameter is an overshoot located in the exponential layer at the
outflow boundary; undershoots are either absent or an order of magnitude
smaller. This is precisely the regime addressed by the boundary model of
Section~\ref{s:gb} and by the post-processing of
Section~\ref{ss:post}, and it is where the predicted parameters improve
the solution most: the overshoots are reduced from between ten and
thirty per cent to at most two per cent, without a visible smearing of
the interior features. It is worth noting that the reduction is largest
in Example~\ref{ex:lshape}, the only example posed on a non-convex
domain, for which the solution of \eqref{eq:cd} does not possess the
regularity assumed in the error estimate of Section~\ref{ss:supg}.

A second limitation is shared with the whole approach and with the SUPG
method itself: nothing guarantees that the resulting discrete solution
satisfies a discrete maximum principle. The undershoots and overshoots
reported in Tables~\ref{tab:compare} and~\ref{tab:further} are small but
they are not zero, in contrast to the nonlinear methods discussed in
\cite{BJK23}, which respect such principles by
construction. What the present approach offers instead is that these
methods are nonlinear and the convergence of their solvers is a
recognized bottleneck, whereas the discrete problem solved here remains
linear and the parameters are obtained from a single evaluation of a
trained model. The post-processing of Section~\ref{ss:post} reduces the
remaining overshoots along outflow boundaries but is a correction rather
than a guarantee.

Finally, the models are trained on a particular family of problems and
meshes, and their predictions on a new problem are only as reliable as
the similarity of that problem to the training data. The features are
local and dimensionless, which is what makes the trained models
transferable to new domains and new data at all; the numerical results
of Section~\ref{s:further}, obtained on problems not used for training,
support this, but they do not establish it in general.

% ---------------------------------------------------------------------
\section{Conclusions}\label{s:concl}

We have proposed a method for computing the stabilization parameters of
the SUPG method on anisotropically adapted meshes, in which the
parameter is predicted cell by cell using gradient boosted regression
trees. In comparison with the approach of \cite{KP26-1} the
learning target is the decadic logarithm of the optimized parameter
rather than a correction factor to a reference value, and the model
receives more local quantities, including
quantities evaluated on the upstream neighbour of each cell. The
expensive a~posteriori optimization of the parameters is required only
to generate the training data.

On the benchmark problems considered, the resulting discrete solutions
exhibit undershoots and overshoots smaller by up to an order of
magnitude than those obtained with the neural network approach, and at
the same time a sharper approximation of the interior layers. Since a
larger amount of artificial diffusion suppresses oscillations at the
cost of smearing the layers, the simultaneous improvement of both
indicates that the predicted parameters distribute the stabilization
more accurately rather than merely increasing it. The approach applies
to meshes on which the usual shape-regularity assumption is violated and
on which a comparable accuracy is reached with a number of mesh cells
smaller by two orders of magnitude than on isotropic refinements.

\section*{Acknowledgements}
The financial support for the present work was provided by Charles
University project GAUK No.~240325.

\bibliographystyle{plain}
\bibliography{ref}

\end{document}